\documentclass[11pt,a4paper]{article}
\usepackage[a4paper,margin=1in]{geometry}
\usepackage{amsmath,amssymb,amsthm,microtype}
\usepackage[T1]{fontenc}
\usepackage{lmodern}
\usepackage[hidelinks]{hyperref}
\hypersetup{pdftitle={Sobolev regularity for the two-dimensional Euler equations in planar domains with corners},pdfauthor={Wen Guo}}

\allowdisplaybreaks[1]
\numberwithin{equation}{section}
\newtheorem{theorem}{Theorem}[section]

\newtheorem{lemma}[theorem]{Lemma}
\newtheorem{proposition}[theorem]{Proposition}
\theoremstyle{definition}
\newtheorem{remark}{Remark}[section]
\newcommand{\K}{\mathcal K}
\newcommand{\R}{\mathbb R}
\newcommand{\dd}{\,\mathrm d} 
\renewcommand{\u}{\mathbf{u}}
\DeclareMathOperator{\curl}{curl}
\DeclareMathOperator{\diver}{div}
\title{Sobolev Regularity for the Two-Dimensional Euler Equations in Planar Domains with Corners}
\author{Wen Guo\thanks{Corresponding author. School of Mathematical Sciences, Shanghai Jiao Tong University, Shanghai, China. Email: \href{mailto:guo-wen@sjtu.edu.cn}{guo-wen@sjtu.edu.cn}}}
\date{\today}
\begin{document}
\makeatletter
\immediate\write\@auxout{\string\citation{wedge-bib-style}}
\makeatother
\maketitle
\begin{abstract}
We determine which Sobolev orders \(s>2\) are preserved by the velocity
of a two-dimensional incompressible Euler flow in a wedge of opening
\(0<\alpha<\pi\) with impermeable edges. For every initial velocity in
\(H^s_\sigma\), global strong well-posedness holds precisely for
\(2<s<\pi/\alpha\) in an acute wedge and for \(2<s<4\) in a quadrant;
there is no such order in an obtuse wedge. Outside these ranges,
smooth initial velocities can lose \(H^s\) regularity instantly.
When \(\pi/\alpha\) is not an integer, the initial velocity can be
supported strictly inside the wedge: the vorticity stays away from
the vertex for short times, yet the velocity immediately fails to
belong to \(H^{\pi/\alpha}\) in any neighborhood of the vertex.
At integer exponents, the loss comes from a logarithmic term generated by transport
of the vorticity at the vertex. On bounded simply connected curvilinear polygons with sufficiently
smooth edges, we prove global strong well-posedness whenever the
corresponding positive condition holds at each corner.
\end{abstract}

\section{Introduction}

Let \(\Omega\) be either the infinite wedge
\[
 \K=\{x=(r\cos\theta,r\sin\theta):r>0,\ 0<\theta<\alpha\},
 \qquad 0<\alpha<\pi ,
\]
or a bounded simply connected planar domain with finitely many corners.
The velocity \(\u=(u_1,u_2)\) and pressure \(p\) satisfy
\begin{equation}\label{eq:euler}
 \begin{cases}
 \partial_t \u+(\u\cdot\nabla)\u+\nabla p=0,\quad \diver \u=0,
       & x\in\Omega,\quad t>0,\\
 \u\cdot n=0,& x\in\partial\Omega,\quad t>0,\\
 \u(0,x)=\u_0(x),&x\in\Omega.
 \end{cases}
\end{equation}
Write \(H^s(\Omega)\) as the usual Sobolev spaces. We denote by \(L^2_\sigma(\Omega)\) the
subspace of \(L^2(\Omega)^2\) consisting of divergence-free fields tangent to $\partial\Omega$. For \(s\ge0\), set
\(H^s_\sigma(\Omega):=H^s(\Omega)^2\cap L^2_\sigma(\Omega)\),
equipped with the \(H^s\) norm. By \emph{strong
well-posedness in \(H^s\)} we mean existence, uniqueness and  continuous dependence in \(C([0,T];H^s_\sigma(\Omega))\) for the distributional Euler
equations. For \(s>2\) the
velocity is spatially Lipschitz. 
Throughout the paper, we write \(\omega=\curl\u=\partial_1 u_2-\partial_2 u_1\) and let the initial data $\u_0$ satisfy the compatibility conditions: $\diver \u_0 = 0$, and $\u_0 \cdot n  = 0$ on $\partial\Omega$.

\subsection{Main results}
For a wedge with angle \(\alpha\), we ask which Sobolev orders \(s>2\)
are preserved by the Euler evolution for every \(\u_0\in H^s_\sigma(\K)\).
This question arose in our study of the vanishing-viscosity limit in
domains with corners~\cite{gw}: the leading-order velocity in the outer
expansion solves the Euler equations, and the error estimates require
this velocity to retain sufficient Sobolev regularity.

\begin{theorem}[Strong Sobolev classification on a straight wedge]\label{th:acute}
Let \(\K\) be the straight wedge with the angle \(0<\alpha<\pi\) as introduced,
let \(\lambda=\pi/\alpha\), and fix \(s>2\).
\begin{enumerate}
\renewcommand{\theenumi}{\roman{enumi}}
\renewcommand{\labelenumi}{\textup{(\theenumi)}}
\item\label{case:acute} \(0<\alpha<\pi/2\).
If \(2<s<\lambda\), the Euler problem~\eqref{eq:euler} is globally strongly
well-posed in \(H^s_\sigma(\K)\). If \(s\ge\lambda\), there exists
\(\u_0\in H^s_\sigma(\K)\cap C_c^\infty(\overline{\K})^2\) for which the
unique strong solution loses \(H^\lambda\) regularity near the corner
for any small \(t>0\). Moreover, if \(\lambda\notin\mathbb N\), such a
\(\u_0\) can be chosen in \(C_c^\infty(\K)^2\).
\item\label{case:right} \(\alpha=\pi/2\).
If \(2<s<4\), the Euler problem~\eqref{eq:euler} is globally strongly
well-posed in \(H^s_\sigma(\K)\). If \(s\ge4\), there exists
\(\u_0\in H^s_\sigma(\K)\cap C_c^\infty(\overline{\K})^2\) for which the
unique strong solution loses \(H^4\) regularity near the corner
for any small \(t>0\).
\item\label{case:obtuse} \(\pi/2<\alpha<\pi\).
There exists \(\u_0\in H^s_\sigma(\K)\cap C_c^\infty(\K)^2\) for which
\eqref{eq:euler} has no solution in \(C([0,T];H^s_\sigma(\K))\) for any
\(s>2\) and any \(T>0\). These data do, however, admit a global finite-energy
weak solution whose vorticity belongs to \(C_c^\infty(\K)\) for all
\(t\ge0\) but whose velocity loses \(H^\lambda\) regularity near the corner
for any small \(t>0\).
\end{enumerate}
\end{theorem}

Equivalently, for a fixed \(s>2\) the set of openings with strong
well-posedness for \emph{all} \(H^s\) data is
\[
 \begin{cases}
 (0,\pi/s)\,\cup\,\{\pi/2\},&2<s<4,\\
 (0,\pi/s),&s\ge4.
 \end{cases}
\]

\begin{remark}[Vanishing vorticity near the vertex]\label{rem:vanishing-vorticity}
Suppose that $\omega_0 := \nabla \times \u_0$ vanishes near the vertex. Fix $T>0$ and assume that the inverse of the flow $(t,x) \mapsto \Phi_t^{-1}(x)$ extends continuously to the vertex, with $\Phi^{-1}_t(\mathbf{0}) = \mathbf{0}$ for $t\in [0,T]$. By vorticity transport, $\omega:= \nabla \times \u $ vanishes on $[0,T]\times \mathcal{K}\cap B_{\rho_T}(\mathbf{0})$ for some $\rho_T>0$.
There the stream function and both velocity components are harmonic.
The leading order in the harmonic expansion of the stream function near the vertex is \(c_1(t) r^\lambda\sin(\lambda\theta)\), and
\[
 \nabla^\perp\!\bigl(r^\lambda\sin(\lambda\theta)\bigr)\in H^\lambda(\K_1)^2
 \quad\Longleftrightarrow\quad \lambda\in\mathbb N.
\]
For noninteger \(\lambda\), we will see in Section~\ref{sec:noninteger} that one can construct a solution to \eqref{eq:euler} such that \(c_1(t)\ne0\) for all sufficiently small \(t>0\), so the velocity
immediately loses \(H^\lambda\) regularity at the vertex. For integer \(\lambda\), however, every mode
\(r^{n\lambda}\sin(n\lambda\theta)\) is a harmonic polynomial. The stream function can therefore be extended harmonically across the vertex, implying a locally smooth velocity, as in the quadrant case treated by Guo and Wang~\cite[Theorem~1.1]{gw}. For such $\lambda$, we will see in Section~\ref{sec:integer} another mechanism for the formation of singularities -- the failure of the corner compatibility condition under vorticity transport.

For general data in the quadrant, impermeability forces \(\omega(t,\mathbf{0})=0\) for a
\(C^1\) velocity and hence rules out the quadratic logarithmic term.
The first logarithmic term that vorticity transport can generate is of
degree four (Section~\ref{sec:quadrant-loss}).
\end{remark}

On a bounded curvilinear polygon, imposing the corresponding positive
range at each vertex gives a sufficient condition for global well-posedness.

\begin{theorem}[The positive wedge ranges on a bounded curvilinear polygon]
\label{th:bounded}
Let \(s>2\). Let \(\Omega\subset\R^2\) be a bounded
simply connected Jordan domain whose boundary consists of finitely many
regular \(C^{\lceil s\rceil+2,\gamma}\) arcs up to their endpoints,
\(0<\gamma<1\).
Assume the arcs meet only at their endpoints and that at each junction
there is either a smooth continuation of the same regularity or a
corner of opening \(0<\alpha_j<\pi\). Suppose that at every corner
\begin{equation}\label{eq:bounded-angles}
 0<\alpha_j<\pi/s
          \qquad\mathrm{or}\qquad
          \alpha_j=\pi/2\quad\mathrm{and}\quad 2<s<4.
\end{equation}
Then every \(\u_0\in H^s_\sigma(\Omega)\)
admits a unique global Euler solution
\(\u\in C([0,\infty);H^s_\sigma(\Omega))\) in this class.
For each finite \(T\), the map \(\u_0\mapsto\u\) is continuous into
\(C([0,T];H^s_\sigma(\Omega))\).
\end{theorem}

\subsection{Related work}

\paragraph{Smooth boundaries.} On 2D smooth bounded domains with
impermeable walls, the classical solution for smooth initial velocity
exists for all time, without a smallness assumption
(Wolibner \cite{wolibner}; Kato \cite{kato67}). In Sobolev spaces the
local theory of Ebin and Marsden \cite{em} and Kato and Lai \cite{kl},
together with two-dimensional vorticity transport and the smooth-domain
elliptic estimates, gives a unique global \(C_tH^m\) solution for
integer \(m\ge3\). For bounded initial vorticity, Yudovich \cite{yud} proved global
existence and uniqueness in the finite-energy, bounded-vorticity class.
For initial vorticity in \(L^p\), \(1<p<\infty\), global weak
existence also holds.

\paragraph{Nonsmooth boundaries.} In domains with corners, the same vorticity
transport law holds, but recovering \(\u=\nabla^\perp\psi\) from
\(\Delta\psi=\omega\) need no longer preserve the smooth-domain
regularity. Zaj{\k{a}}czkowski \cite{zaj} studied the relation between Sobolev regularity and the largest angle for two problems with nonzero normal velocity.
For impermeable boundaries, G\'erard-Varet and Lacave
\cite[Theorem 1]{gvla} proved global weak existence on bounded simply
connected open sets, also allowing the removal of finitely many
disjoint connected compact obstacles of positive Sobolev capacity.
For tangent solenoidal \(L^2\) initial velocity with vorticity in
\(L^p\), \(1<p\le\infty\), their solution has vorticity
in \(L^\infty_tL^p_x\). Bardos, Di Plinio and Temam
\cite{bardos} obtained weak existence results on bounded convex domains.

Lacave, Miot and Wang \cite[Theorem 1.1]{lmw} proved uniqueness
in the bounded-vorticity class for a bounded simply connected domain
with \(C^{2,\gamma}\) boundary away from finitely many corners, each
locally a straight sector of opening \(0<\alpha_j\le\pi/2\).
They obtain a log-Lipschitz bound for the velocity pushed forward
to the disk. Di Plinio and Temam \cite{dp} obtain the elliptic
estimates at large \(p\) needed for Yudovich theory on polygonal domains
with angles at most \(\pi/2\). For bounded domains with convex corners,
Lacave and Zlato\v{s} \cite{lz} treat vorticity initially constant near
the entire boundary. On the infinite obtuse wedge, Agrawal and Nahmod
\cite[Theorem~3.5]{an} prove existence in the bounded-vorticity class;
their uniqueness theorem additionally assumes a sign condition and
one-sided support.

The regularity of vorticity on domains with corners has also been studied.
Itoh, Miura and Yoneda \cite{ito} estimate the growth of the vorticity
gradient at acute corners and exhibit loss of vorticity continuity at
obtuse corners. On an infinite acute wedge, Choi~\cite[Theorems~C and~D]{choi}
identifies the sharp threshold \(k+\gamma=\lambda-1\) for vorticity in
\(C^{k,\gamma}\) under an additional weighted H\"older hypothesis;
the endpoint is included precisely when \(\lambda\notin\mathbb N\).
In his noninteger counterexample the initial vorticity is smooth, but
the initial velocity already contains a corner singularity, which the
flow transmits to the vorticity. In Section~\ref{sec:noninteger} we
start instead with a smooth velocity supported strictly inside the wedge.
The leading corner coefficient satisfies \(c(0)=0\) and \(c'(0)\ne0\):
the velocity immediately loses \(H^\lambda\) while the vorticity remains
zero near the vertex. For integer $\lambda=k\ge3$, the initial velocity in Choi's counterexample
already contains a logarithmic corner term.
In Section~3.2, we choose a smooth initial velocity whose vorticity
satisfies the corner compatibility condition and show that transport
immediately breaks this condition, generating a logarithmic corner
term and loss of $H^k$ regularity.

Guo and Wang~\cite[revised manuscript, Appendix~B]{gw} also obtain loss of \(H^4\) regularity in a
quadrant in their study of the vanishing-viscosity limit. In
Section~\ref{sec:quadrant-loss} we recover this obstruction by the same
resonance argument as for acute wedges with integer exponent.

\paragraph{Organization.}
Section~\ref{sec:positive} derives the Hodge estimate from the
Sobolev corner decomposition of Aza\"{\i}ez, Dauge and Maday
\cite{azaiezdaugemaday}, then proves global well-posedness by vorticity
transport.
Section~\ref{sec:loss}
constructs the counterexamples, following either the first harmonic
coefficient (see \cite{coeff} for elliptic coefficient formulas) or
a resonant vorticity term along the flow. Section~\ref{sec:bounded}
proves the positive result on bounded domains.

\section{Strong well-posedness in the wedge}\label{sec:positive}

We prove the positive assertions of Theorem~\ref{th:acute}: \(2<s<\lambda\)
in an acute wedge, and \(2<s<4\) in the quadrant. We combine the Hodge estimate with vorticity transport to obtain local
well-posedness. A logarithmic bound for \(\|\nabla\u\|_\infty\) then yields
global existence.

Write \(J(v_1,v_2)=(-v_2,v_1)\), \(\nabla^\perp=J\nabla\), and
let \(P\) denote the \(L^2\)-orthogonal projection onto \(L^2_\sigma(\Omega)\). Then
\begin{equation}\label{eq:transport}
 \partial_t\omega+\u\cdot\nabla\omega=0,\qquad
 (\u\cdot\nabla)\u=\omega J\u+\nabla(|\u|^2/2).
\end{equation}
In the wedge the finite-energy stream can be normalized by
\begin{equation}\label{eq:stream}
 \u=\nabla^\perp\psi,\qquad
 \Delta\psi=\omega,\qquad \psi|_{\theta=0,\alpha}=0 .
\end{equation}
Indeed, impermeability makes the stream constant on each edge of the wedge. The
difference of the two constants is, up to sign, the arc flux
\(F=r\int_0^\alpha u_r(r,\theta)\dd\theta\).
If \(F\ne0\), Cauchy--Schwarz gives
\(\int_{\K_1}|\u|^2\dd x\ge (|F|^2/\alpha)\int_0^1\dd r/r=\infty\).
Thus both constants may be set to zero. Angular Poincar\'e then gives
\begin{equation}\label{eq:stream-hardy}
 \|\psi/r\|_2\le C_\alpha\|\nabla\psi\|_2=C_\alpha\|\u\|_2 .
\end{equation}
These identities hold first on annular sectors. By
\eqref{eq:stream-hardy}, radial cutoffs at zero and infinity converge
in the gradient norm. The resulting zero-trace streams can be
approximated there by compactly supported smooth functions. Testing
the harmonic equation this way shows that a curl-free field in \(L^2_\sigma(\K)\)
is zero: finite energy fixes the velocity recovered from its curl.

\subsection{The Hodge estimate in the wedge}\label{sec:wedge-shift}

\begin{theorem}[Dirichlet corner decomposition, Aza\"{\i}ez--Dauge--Maday]\label{th:dirichlet-corner}
Let \(\K_R=\K\cap B_R(\mathbf0)\), \(0<\alpha<\pi\), and set
\(\lambda_j=j\pi/\alpha\) for \(j=1,2,\ldots\).
Suppose \(\psi\in H^1(\K_2)\) vanishes on the two straight edges of \(\K_2\) and
\(\Delta\psi=\omega\in H^{b-1}(\K_2)\), where \(b\ge1\) is real and
\(b\ne\lambda_j\) for every \(j\). On \(\K_1\),
\begin{equation}\label{eq:sobolev-corner-split}
 \psi=\psi_{\rm reg}+\sum_{\lambda_j<b}c_j S_{\lambda_j},
 \qquad \psi_{\rm reg}\in H^{b+1}(\K_1).
\end{equation}
For \(\lambda_j\notin\mathbb N\), \(S_{\lambda_j}=r^{\lambda_j}\sin(\lambda_j\theta)\).
For \(\lambda_j=n\in\mathbb N\), one can take
\[
 S_n=r^n\left[\log r\,\sin(n\theta)+\theta\cos(n\theta)
       -(-1)^j\alpha\left(\frac{\sin\theta}{\sin\alpha}\right)^n\right].
\]
\end{theorem}

This is the local form of \cite[Ch.~IV, \S9.b, Theorem~9.6, (9.2) and (9.8)]{azaiezdaugemaday}.
To apply the polygonal theorem, multiply \(\psi\) by a radial cutoff
equal to one near \(\overline{\K_1}\) and supported in \(r<2\).
The cutoff terms are supported away from the vertex, where standard
elliptic estimates apply. The polynomial correction in \(S_n\) ensures
the zero boundary trace; the harmonic polynomial \(r^n\sin(n\theta)\)
is absorbed into the regular part. See also Melenk and
Rojik~\cite{melenkrojik} for sectorial shift estimates.

\begin{lemma}[Hodge estimate]\label{lem:shift}
For every real \(1\le b<\lambda=\pi/\alpha\),
\begin{equation}\label{eq:shift}
 \|\u\|_{H^b(\K)}
 \le C_{\alpha,b}\bigl(\|\u\|_2+\|\omega\|_{H^{b-1}(\K)}\bigr),
 \qquad \u\in L^2_\sigma(\K),\quad \omega=\curl\u .
\end{equation}
In the quadrant the same estimate holds for every \(2<b<4\)
provided \(\omega(\mathbf0)=0\).
\end{lemma}

\begin{proof}
Let \(\psi\) be the stream function in \eqref{eq:stream}, normalized to
vanish on both edges. Then \(\u=\nabla^\perp\psi\) and \(\Delta\psi=\omega\).
For \(1\le b<\pi/\alpha\) the sum in \eqref{eq:sobolev-corner-split}
is empty, so \(\psi\in H^{b+1}(\K_1)\). 

Suppose now that \(\alpha=\pi/2\) and \(2<b<4\). Since \(\lambda_j=2j\),
Theorem~\ref{th:dirichlet-corner} gives \(\psi=\psi_{\rm reg}+c_1 S_2\), where
\[
 S_2=r^2\left(\log r\,\sin 2\theta+\theta\cos 2\theta
                      +\tfrac{\pi}{2}\sin^2\theta\right),
 \qquad \psi_{\rm reg}\in H^{b+1}(\K_1).
\]
The sum of the logarithmic and angular terms is harmonic, and
\(\Delta(\pi y^2/2)=\pi\); thus \(\Delta S_2=\pi\).
Since \(S_2\) vanishes on both axes, so does \(\psi_{\rm reg}\).
The embedding \(H^{b+1}(\K_1)\hookrightarrow C^2(\overline{\K_1})\)
allows us to differentiate each trace twice along its axis:
\[
 \partial_{xx}\psi_{\rm reg}(\mathbf0)
 =\partial_{yy}\psi_{\rm reg}(\mathbf0)=0.
\]
At the vertex the identity \(\Delta\psi_{\rm reg}=\omega-\pi c_1\)
therefore gives \(\pi c_1=\omega(\mathbf0)=0\), since both sides are
continuous. Hence \(\psi\in H^{b+1}(\K_1)\) in this case as well.

Applying the closed graph theorem to restriction
\(\psi\mapsto\psi|_{\K_1}\) into \(H^{b+1}(\K_1)\), with the graph norm
\(\|\psi\|_{H^1(\K_2)}+\|\Delta\psi\|_{H^{b-1}(\K_2)}\) on streams
satisfying the stated boundary and compatibility conditions, gives
\begin{equation}\label{eq:dirichlet-local}
 \|\psi\|_{H^{b+1}(\K_1)}
 \le C_{\alpha,b}\bigl(\|\omega\|_{H^{b-1}(\K_2)}
                      +\|\psi\|_{H^1(\K_2)}\bigr).
\end{equation}

By \eqref{eq:stream-hardy}, \(\|\psi\|_{H^1(\K_2)}\le C_\alpha\|\u\|_2\),
so \eqref{eq:dirichlet-local} bounds \(\u=\nabla^\perp\psi\) near the vertex.
Away from the vertex, interior and flat-boundary elliptic estimates
and Poincar\'e's inequality on a fixed-size cover give the same bound.
A partition of unity with bounded overlap then yields \eqref{eq:shift}.
\end{proof}

\subsection{Local well-posedness in the wedge}\label{sec:wedge-transport}

\begin{proposition}[Local well-posedness]\label{prop:wedge-local}
Suppose \(0<\alpha<\pi/2\) and \(2<s<\pi/\alpha\), or
\(\alpha=\pi/2\) and \(2<s<4\). For each \(M>0\) there is a time
\(T=T(\alpha,s,M)>0\) such that every
\(\u_0\in H^s_\sigma(\K)\) with
\(\|\u_0\|_{H^s}\le M\) gives a unique solution
\(\u\in C([0,T];H^s_\sigma(\K))\) of \eqref{eq:euler}.
If such initial velocities \(\u_{0,n}\) converge to \(\u_0\) in \(H^s\),
their solutions \(\u_n\) converge to \(\u\) in \(C([0,T];H^s_\sigma(\K))\).
\end{proposition}

\begin{proof}
A linear change of coordinates and successive finite
reflections~\cite[proof of Proposition~3.1]{gaudin} give an extension
operator \(E\) bounded on \(H^b\) for \(0\le b\le s\), with
\(\|Ev\|_\infty\lesssim\|v\|_\infty\) and
\(\|\nabla Ev\|_\infty\lesssim\|\nabla v\|_\infty\).
If \(v\) is tangent to the boundary, its extended Lipschitz flow
preserves \(\K\). The restriction of the solution \(W\) of
\(\partial_tW+Ev\cdot\nabla W=0\), \(W(0)=E\omega_0\), is therefore
the vorticity transported by \(v\). We use the standard estimate
\begin{equation}\label{eq:tame}
 \frac{\dd}{\dd t}\|W\|_{H^{s-1}(\R^2)}
 \le C_s\bigl(\|\nabla Ev\|_\infty\|W\|_{H^{s-1}(\R^2)}
       +\|Ev\|_{H^s(\R^2)}\|W\|_\infty\bigr).
\end{equation}
To see this, put \(q=s-1\), \(\Lambda=(1-\Delta)^{1/2}\) and \(V=Ev\).
For each component one has
\[
 [\Lambda^q,V_j]\partial_j W
 =[\Lambda^q\partial_j,V_j]W-\Lambda^q((\partial_jV_j)W).
\]
By the Kato--Ponce commutator estimate~\cite[Appendix~B, proof of Lemma~2.2]{duerinckx} and the product estimate~\cite[Lemma~2.1]{duerinckx}, the right-hand side is bounded in \(L^2(\R^2)\) by
\[
 C_q\bigl(\|\nabla V\|_\infty\|W\|_{H^q}
                 +\|V\|_{H^{q+1}}\|W\|_\infty\bigr).
\]
Pair the commuted equation with \(\Lambda^qW\). Integration by parts in
the transport term contributes at most
\(\tfrac12\|\diver V\|_\infty\|W\|_{H^q}^2\).
This gives \eqref{eq:tame} first for smooth fields and then in
integrated form by regularization. A source \(F\) contributes
\(\|F\|_{H^q}\). In particular, if \(V\) is bounded in \(L^\infty_tH^s\),
the embedding \(H^q\hookrightarrow L^\infty\) gives
\[
 \sup_{0\le t\le T}\|W(t)\|_{H^q}\le C_T
 \bigl(\|W(0)\|_{H^q}+\|F\|_{L^1_tH^q}\bigr).
\]

Starting from \(\u^{(0)}=\u_0\) and \(\omega^{(0)}=\omega_0=\curl\u_0\), set
\begin{align}
 &\partial_t\omega^{(n+1)}+\u^{(n)}\cdot\nabla\omega^{(n+1)}=0,
 \qquad \omega^{(n+1)}(0)=\omega_0,\label{eq:picard-w}\\
 &\u^{(n+1)}(t)=\u_0-\int_0^t
 P\bigl(\omega^{(n+1)}J\u^{(n)}\bigr)(\tau)\dd\tau .
 \label{eq:picard-u}
\end{align}
The projected velocity belongs to \(L^2_\sigma(\K)\). Since
\(\curl(Pf)=\curl f\) and \(\curl(\omega Jv)=\diver(\omega v)\),
taking the curl in \eqref{eq:picard-u} and using \eqref{eq:picard-w} gives
\(\curl\u^{(n+1)}=\omega^{(n+1)}\). In the quadrant, tangency of \(\u_0\)
implies \(\omega_0(\mathbf0)=0\), and each transport equation preserves
this condition since the flow fixes the vertex. If
\(\sup_{0\le t\le T}\|\u^{(n)}(t)\|_{H^s}\le M_1\), then \eqref{eq:tame} and \eqref{eq:picard-u} yield
\[
 \sup_{0\le t\le T}\|\omega^{(n+1)}(t)\|_{H^{s-1}}\le Ce^{CM_1T}\|\omega_0\|_{H^{s-1}},
 \qquad \|\u^{(n+1)}-\u_0\|_{C_tL^2}\le TM_1\|\omega_0\|_\infty .
\]
By Lemma~\ref{lem:shift}, choosing \(M_1\) large enough and then \(T\)
small enough gives uniform bounds for the iterates in \(L^\infty_tH^s\) and their curls in \(L^\infty_tH^{s-1}\), with \(T\) depending only on \(\alpha,s,M\).

Write \(d^{(n)}=\u^{(n)}-\u^{(n-1)}\) and \(\eta^{(n)}=\curl d^{(n)}\). Then
\[
 (\partial_t+\u^{(n)}\cdot\nabla)\eta^{(n+1)}
 =-d^{(n)}\cdot\nabla\omega^{(n)},\qquad \eta^{(n+1)}(0)=0 .
\]
For \(0<\delta<\min\{1,s-2\}\), Sobolev embedding gives
\[
 \|d^{(n)}\cdot\nabla\omega^{(n)}\|_2
 \le\|d^{(n)}\|_{L^{2/\delta}}\|\nabla\omega^{(n)}\|_{L^{2/(1-\delta)}}
 \le C_M\|d^{(n)}\|_{H^1}.
\]
The \(L^2\) transport estimate bounds \(\eta^{(n+1)}\).
Subtracting \eqref{eq:picard-u} at two consecutive indices gives the
integrand \(P(\eta^{(n+1)}J\u^{(n)}+\omega^{(n)}Jd^{(n)})\).
The \(L^2\) contraction of \(P\) and the uniform supremum bounds give,
for \(T\le1\),
\[
 \|d^{(n+1)}\|_{C_tL^2}+\|\eta^{(n+1)}\|_{C_tL^2}
 \le C_MT\|d^{(n)}\|_{C_tH^1}.
\]
By \eqref{eq:shift} at \(b=1\), the iteration is a contraction in
\(C_tH^1\) after decreasing \(T\). Its limit \(\u\in C_tH^1\cap L^\infty_tH^s\) satisfies
\[
 \partial_t\omega+\u\cdot\nabla\omega=0,\qquad
 \u(t)=\u_0-\int_0^t P(\omega J\u)(\tau)\dd\tau .
\]
For the limiting velocity let \(V=E\u\) and let \(W\) be transported
by \(V\) from \(E\omega_0\). Its restriction equals \(\omega\) by
uniqueness for scalar transport. The Lipschitz flow and its Jacobian
bound give \(W\in C_tL^2\), by approximation of the initial scalar in
\(L^2\). Together with the uniform \(H^q\) bound this gives weak
continuity in \(H^q\). Applying \eqref{eq:tame} from any time \(\tau\),
both forward and backward, gives
\(\|W(t)\|_{H^q}\le e^{C_M|t-\tau|}\|W(\tau)\|_{H^q}\).
Weak lower semicontinuity then gives convergence of the norms. Hence
\(\omega\in C_tH^q(\K)\). In the quadrant \(\omega(t,\mathbf0)=0\)
by transport, so \eqref{eq:shift} applied to \(\u(t)-\u(\tau)\)
gives \(\u\in C_tH^s\) in both cases.

For pressure recovery put \(f=\omega J\u\). By the \(L^2\) Helmholtz
decomposition, \((I-P)f=\nabla\pi\) for a potential defined up to a
spatial constant. The identity \eqref{eq:transport} gives
\[
 \nabla p=-(I-P)f-\nabla(|\u|^2/2).
\]
Both terms belong to \(C_tL^2\), and \(\partial_t\u=-Pf\) gives
\eqref{eq:euler} in distributions. Conversely, for a distributional
solution in \(C_tH^s_\sigma\), taking the curl shows that
\(\u(t)-\u_0+\int_0^t P(\omega J\u)\dd\tau\) is a curl-free field
in \(L^2_\sigma(\K)\). It vanishes by the uniqueness following
\eqref{eq:stream-hardy}.

The same \(L^2\) difference estimates with the initial differences
included, followed by Gronwall's inequality, give uniqueness and
stability in \(C_tH^1\). Suppose now \(\u_{0,n}\to\u_0\) in \(H^s\).
Interpolation with the uniform \(H^s\) bound gives
\(\u_n\to\u\) in \(C_tH^q\). Set \(V_n=E\u_n\), and let \(W_n\) solve
plane transport by \(V_n\) from \(E\omega_{0,n}\).

Fix \(g\in C_c^\infty(\R^2)\) and transport it by \(V\), writing the
result as \(G\). For \(Z=\nabla G\) one has
\[
 (\partial_t+V\cdot\nabla)Z=-(DV)^{\mathsf T}Z,\qquad Z(0)=\nabla g .
\]
Since \(H^q(\R^2)\) is an algebra, the source is bounded in \(H^q\) by
\(C\|V\|_{H^s}\|Z\|_{H^q}\). Regularizing \(V\), applying
\eqref{eq:tame} to \(Z\), and passing to the limit yields
\(\|Z\|_{L^\infty_tH^q}\le C_T\|\nabla g\|_{H^q}\).
The equation for \(W_n-G\) has velocity \(V_n\) and source
\((V-V_n)\cdot\nabla G\). The equation for \(W-G\) has velocity \(V\)
and zero source. The inhomogeneous bound thus gives
\[
 \begin{aligned}
 \|W_n-W\|_{C_tH^q}
 \le C_T\bigl(&\|E\omega_{0,n}-g\|_{H^q}+\|E\omega_0-g\|_{H^q}\\
 &+T\|V_n-V\|_{C_tH^q}\|\nabla G\|_{L^\infty_tH^q}\bigr).
 \end{aligned}
\]
First let \(n\to\infty\) at fixed \(g\), then approximate \(E\omega_0\)
in \(H^q(\R^2)\) by such \(g\). This proves convergence of the
vorticities in \(C_tH^q(\K)\) by restriction. In the quadrant, \(\omega_n-\omega\) vanishes at the vertex, so \eqref{eq:shift} applies to \(\u_n-\u\) there as well. Together with \(C_tL^2\) convergence this gives
\(\u_n\to\u\) in \(C([0,T];H^s_\sigma(\K))\).

Finally, \((P(\omega J\u),\u)_{L^2}=(\omega J\u,\u)_{L^2}=0\)
gives conservation of kinetic energy. The area-preserving flow conserves
\(\|\omega\|_2\) and \(\|\omega\|_\infty\).
\end{proof}

\subsection{Global continuation in acute wedges and the quadrant}\label{sec:wedge-global}

By Proposition~\ref{prop:wedge-local}, a bound on the \(H^s\) norm on
each finite interval suffices for global continuation. We obtain this
bound from a logarithmic estimate for \(\|\nabla\u\|_\infty\).
In an acute wedge we use a sector estimate near the vertex and a
smooth-domain estimate elsewhere. In the quadrant we instead use
reflection across the coordinate axes.

\begin{lemma}[A localized logarithmic bound]\label{lem:log}
If \(\lambda>2\), \(0<\gamma<1\), \(\u\in L^2_\sigma(\K)\), and
\(\omega=\curl\u\in L^2\cap C^{0,\gamma}(\overline{\K})\), then for
\(M=\|\omega\|_\infty>0\),
\begin{equation}\label{eq:log}
 \|\nabla \u\|_\infty\le C_{\alpha,\gamma}
 \left[\|\u\|_2+\|\omega\|_2+
 M\left(1+\log\left(1+\frac{[\omega]_{C^{0,\gamma}}}{M}\right)\right)
 \right].
\end{equation}
If \(M=0\), then \(\u=0\).
\end{lemma}

\begin{proof}
Write \(\u=\nabla^\perp\psi\), with \(\Delta\psi=\omega\) and
\(\psi=0\) on both edges. To estimate \(D^2\psi\) near the vertex,
we choose a smooth radial cutoff \(0\le\chi\le1\), equal to one for
\(r\le2\) and zero for \(r\ge3\), and put \(f=\chi\omega\).
Let \(\psi_f\) be the Dirichlet Green solution of \(\Delta\psi_f=f\)
in the whole wedge, with zero trace on both edges. In \(\K_2\),
\[
 \psi=\psi_f+h,\qquad
 \Delta h=\omega-f=(1-\chi)\omega=0,\qquad
 h(r,0)=h(r,\alpha)=0 .
\]
For \(\psi_f\) we use Choi's logarithmic estimate
\cite[Lemma~4.2]{choi}, in which the H\"older norm is weighted by
distance to the vertex. Using the weight at the point in \(\operatorname{supp}f\subset
\overline{B_3(\mathbf0)}\) and
\(\big||x|^\gamma-|y|^\gamma\big|\le |x-y|^\gamma\), we obtain
\[
 [\,|\cdot|^\gamma f\,]_{C^{0,\gamma}}
 \le 3^\gamma[f]_{C^{0,\gamma}}+\|f\|_\infty .
\]
Choi's estimate for \(\nabla^\perp\psi_f\) now gives
\begin{equation}\label{eq:log-cutoff}
 \|D^2\psi_f\|_\infty
 \le C_{\alpha,\gamma}\|f\|_\infty
 \left(1+\log\left(1+\frac{[f]_{C^{0,\gamma}}}{\|f\|_\infty}\right)\right).
\end{equation}
Here and below the logarithmic bound is read as zero for zero data.

The gradient \(\nabla\psi_f\) is bounded near the vertex by \cite[Lemma~A.5]{choi} and is
\(O(r^{-1-\lambda})\) for \(r>6\) by the sector Green
formula for compactly supported data. Thus \(\nabla\psi_f\in L^2\).
Testing its equation by \(\psi_f\) in the energy space and applying
\eqref{eq:stream-hardy}, we obtain
\[
 \|\nabla\psi_f\|_2^2
 =-\int_{\K} f\psi_f\dd x
 \le 3\|f\|_2\left\|\frac{\psi_f}{r}\right\|_2
 \le C_\alpha\|f\|_2\|\nabla\psi_f\|_2 .
\]
In particular, \(\|\nabla\psi_f\|_2\le C_\alpha\|f\|_2\).

Fix \(2<b<\lambda\). Since \(h\) is harmonic in \(\K_2\) and vanishes
on its straight edges, Sobolev embedding (\(b+1>3\)) and
\eqref{eq:dirichlet-local} give
\[
 \|D^2h\|_{L^\infty(\K_1)}
 \le C_{\alpha,b}\|h\|_{H^{b+1}(\K_1)}
 \le C_{\alpha,b}\|h\|_{H^1(\K_2)} .
\]
By Poincar\'e's inequality and the energy estimate for \(\psi_f\),
\[
 \begin{aligned}
 \|h\|_{H^1(\K_2)}
 &\le C_\alpha\|\nabla h\|_{L^2(\K_2)}\\
 &\le C_\alpha\bigl(\|\nabla\psi\|_{L^2(\K_2)}
                    +\|\nabla\psi_f\|_{L^2(\K_2)}\bigr)\\
 &\le C_\alpha\bigl(\|\u\|_2+\|\omega\|_2\bigr).
 \end{aligned}
\]
Since \(f=\chi\omega\), we have \(\|f\|_\infty\le M\) and
\([f]_{C^{0,\gamma}}\le C_\gamma(M+[\omega]_{C^{0,\gamma}})\).
For fixed \(d\ge0\), \(x\mapsto x\log(1+d/x)\) is increasing on \(x>0\).
Thus \eqref{eq:log-cutoff} and the bound for \(h\) give \eqref{eq:log}
on \(\K_1\).

On \(r\ge1\) take a nonnegative partition of unity subordinate to a
bounded-overlap cover by interior disks and boundary half-disks \(D\)
of fixed sizes depending only on \(\alpha\). The enlargement \(3D\)
stays in the interior or meets only the same straight edge, respectively.
For an interior disk take \(\Omega_D=3D\);
for a half-disk, round the two corners of \(3D\) outside \(2D\) to obtain
a smooth domain \(2D\subset\Omega_D\subset 3D\) with the same flat edge
on \(2D\). We use fixed shapes, so all domain constants are uniform in \(D\).
On each patch write \(\psi=h+\psi_D\), where
\(\Delta\psi_D=\omega\) in \(\Omega_D\) and \(\psi_D=0\) on \(\partial\Omega_D\).
Then \(h\) is harmonic on \(2D\) and vanishes on the flat edge of a
boundary half-disk. By the interior or flat-boundary harmonic estimate,
and by the Dirichlet energy estimate for \(\psi_D\),
\[
 \begin{aligned}
 \|D^2h\|_{L^\infty(D)}
 &\le C_\alpha\|\nabla h\|_{L^2(2D)}\\
 &\le C_\alpha\bigl(\|\u\|_{L^2(2D)}
                   +\|\nabla\psi_D\|_{L^2(\Omega_D)}\bigr)
 \le C_\alpha\bigl(\|\u\|_2+\|\omega\|_2\bigr).
 \end{aligned}
\]
For \(\psi_D\), the smooth-domain estimate of Kiselev and \v{S}ver\'ak
\cite[Proposition~2.2]{kiselevsverak} gives
\begin{equation}\label{eq:log-smooth-patch}
 \|D^2\psi_D\|_{L^\infty(\Omega_D)}
 \le C_{\alpha,\gamma}\|\omega\|_{L^\infty(\Omega_D)}
 \left(1+\log\left(1+
 \frac{[\omega]_{C^{0,\gamma}(\overline{\Omega_D})}}
      {\|\omega\|_{L^\infty(\Omega_D)}}\right)\right).
\end{equation}
Both local vorticity norms are bounded by their counterparts on \(\K\).
By the same monotonicity, the bound for \(D^2h+D^2\psi_D\) on \(D\)
is therefore uniform. Multiplying by the partition functions and
summing gives \eqref{eq:log} on \(r\ge1\), completing the estimate.
If \(M=0\), then \(\psi\) itself
is harmonic with zero boundary trace and finite energy, so \(\u=0\).
\end{proof}

\begin{proof}[\normalfont\bfseries Proof of Theorem~\ref{th:acute}(i) for \(2<s<\lambda\).]\leavevmode\\*
Energy, \(\|\omega\|_2\) and \(\|\omega\|_\infty\) are conserved.
For \(2<s<\lambda\) fix \(0<\gamma<\min(1,s-2)\).
Set \(Y=e+\|\u_0\|_2+\|W\|_{H^{s-1}(\R^2)}\) for the extension
transported by \(E\u\), so that
\([\omega]_{C^{0,\gamma}}+\|\u\|_{H^s}\le CY\).
Equation \eqref{eq:log} gives \(\|\nabla\u\|_\infty\le
 C_{\rm data}(1+\log Y)\); the constant is uniform on bounded
initial \(H^s\) sets by the same monotonicity.
The extended scalar has constant supremum norm, and hence
\eqref{eq:tame} gives \(Y'\le C_{\rm data}Y(1+\log Y)\).
Applying Gronwall's inequality to \(1+\log Y\) bounds \(Y\) on
each finite interval. Proposition~\ref{prop:wedge-local} then gives
global existence and continuous dependence on every such interval.
\end{proof}

\begin{proof}[\normalfont\bfseries Proof of Theorem~\ref{th:acute}(ii) for \(2<s<4\).]\leavevmode\\*
For \(2<s<4\), the local construction in
Section~\ref{sec:wedge-transport} preserves \(\omega(t,\mathbf{0})=0\), so
the compatible estimate \eqref{eq:shift} holds throughout its lifespan.
To continue this solution globally it remains to control
\(\|\nabla\u\|_\infty\).
Reflect the velocity across each axis, taking its normal component odd
and its tangential component even. The reflected field belongs to
\(H^1(\R^2)^2\): its traces agree across each axis. It is divergence-free,
and its distributional curl is the odd reflection of \(\omega\) in
both variables, with no measure on the axes. Each entry of its gradient
is a second-order Riesz transform of this curl, up to sign. Hence
\[
 \|\nabla\u(t)\|_{L^p(\K)}
 \le Cp\|\omega(t)\|_{L^p(\K)}
 \le Cp\bigl(\|\omega_0\|_2+\|\omega_0\|_\infty\bigr),
 \qquad 2\le p<\infty.
\]
The linear growth in \(p\) follows from the weak \((1,1)\) and strong
\((2,2)\) bounds for the second-order Riesz transforms, by interpolation
and duality.

As in the acute case, put
\[
 Y=e+\|\u_0\|_2+\|W(t)\|_{H^{s-1}(\R^2)},\qquad
 \|W(t)\|_\infty=\|E\omega_0\|_\infty\le C_s\|\omega_0\|_\infty .
\]
Here \(W|_\K=\omega\); \eqref{eq:shift} gives \(\|\u(t)\|_{H^s}\le C_sY(t)\).
Fix \(0<\gamma<\min(1,s-2)\). On the quadrant itself,
Sobolev embedding gives \([\nabla\u]_{C^{0,\gamma}}\le C_sY\).
Since \(|B_\rho(x)\cap\K|\ge\pi\rho^2/4\) for \(x\in\K\),
averaging over this set yields
\[
 |\nabla\u(x)|\le
 C\rho^{-2/p}\|\nabla\u\|_{L^p(\K)}+C\rho^\gamma Y.
\]
Take \(\rho=Y^{-1/\gamma}\) and \(p=\max(2,\log Y)\). Then
\(\rho^{-2/p}\le e^{2/\gamma}\) and \(\rho^\gamma Y=1\).
Consequently \(\|\nabla\u\|_\infty\le
C_\gamma(1+\|\omega_0\|_2+\|\omega_0\|_\infty)(1+\log Y)\).
The tame estimate gives
\[
 \frac{\dd}{\dd t}\log Y
 \le C\bigl(1+\|\omega_0\|_2+\|\omega_0\|_\infty\bigr)
       (1+\log Y).
\]
Gronwall's inequality bounds \(Y\) on each finite interval, uniformly
on bounded sets of initial data. Iterating the local theory gives global
existence, uniqueness and continuous dependence there.
\end{proof}

\section{Smooth-data counterexamples in the wedge}
\label{sec:loss}

We establish the sharpness of the regularity ranges in
Theorem~\ref{th:acute}. For noninteger \(\lambda\), we construct initial
velocities supported in the interior for which the first harmonic corner
coefficient satisfies \(c(0)=0\) and \(c'(0)\ne0\). At integer exponents,
including the quadrant, vorticity transport instead generates a logarithmic resonance.

In acute wedges and the quadrant, we use the strong solutions of
Section~\ref{sec:positive} with \(2<\sigma<\lambda\) and \(2<\sigma<4\),
respectively. Their \(C^1\) flows fix the vertex and preserve both edges.
Any higher-order solution must coincide with these solutions by uniqueness
in \(C_tH^\sigma\). The obtuse case is treated in Section~\ref{sec:obtuse}.

\subsection{Acute wedges with noninteger corner exponent}
\label{sec:noninteger}

\begin{proof}[Proof of Theorem~\ref{th:acute}\textup{(i)} for
\(\lambda\notin\mathbb N\)]
We seek a smooth initial velocity whose evolution leaves \(H^\lambda\)
near the vertex. Start with \(\psi_0\in C_c^\infty(\K)\), set
\(\u_0=\nabla^\perp\psi_0\) and \(\omega_0=\Delta\psi_0\), and consider
the \(C_tH^\sigma\) solution from Section~\ref{sec:positive}. Its
Lipschitz flow keeps the vorticity in a compact subset of the interior
for short times, so its stream function \(\psi(t)\) is harmonic near
the vertex. We choose \(\psi_0\) to generate the term
\(c(t)r^\lambda\sin(\lambda\theta)\) there. To isolate this term,
take the first angular sine coefficients of \(\psi\) and \(\omega\)
at each radius:
\[
 \psi_\lambda(t,r)=\frac{2}{\alpha}\int_0^\alpha
       \psi(t,r,\theta)\sin(\lambda\theta)\dd\theta,\qquad
 \omega_\lambda(t,r)=\frac{2}{\alpha}\int_0^\alpha
       \omega(t,r,\theta)\sin(\lambda\theta)\dd\theta .
\]
At fixed \(t\), projecting \(\Delta\psi=\omega\) onto
\(\sin(\lambda\theta)\) gives
\begin{equation}\label{eq:radialnon}
 \psi_\lambda''+\frac{\psi_\lambda'}r
           -\frac{\lambda^2}{r^2}\psi_\lambda=\omega_\lambda .
\end{equation}
Variation of constants in \eqref{eq:radialnon}, with finite energy
at zero and infinity, gives
\begin{equation}\label{eq:radialgreen}
 \psi_\lambda(r)
 =-\frac{1}{2\lambda}\left[
   r^{-\lambda}\int_0^r s^{1+\lambda}\omega_\lambda(s)\dd s
  +r^\lambda\int_r^\infty s^{1-\lambda}\omega_\lambda(s)\dd s
                       \right].
\end{equation}
For \(r\) below the vorticity support, the first integral vanishes and
the second can be taken from zero. Thus
\[
 \psi_\lambda(t,r)=-\frac{r^\lambda}{2\lambda}\int_0^\infty
 s^{1-\lambda}\omega_\lambda(t,s)\dd s
 \mathrel{=:}r^\lambda c(t).
\]
In polar coordinates \(x=(s\cos\theta,s\sin\theta)\), write
\(h(x)=s^{-\lambda}\sin(\lambda\theta)\) and \(\dd x=s\,\dd\theta\,\dd s\).
Substituting the definition of \(\omega_\lambda\) and using \(\lambda\alpha=\pi\) gives
\begin{equation}\label{eq:moment}
\begin{aligned}
 c(t)&=-\frac{1}{2\lambda}\int_0^\infty s^{1-\lambda}
 \left(\frac{2}{\alpha}\int_0^\alpha
 \omega(t,s,\theta)\sin(\lambda\theta)\dd\theta\right)\dd s\\
 &=-\frac{1}{\lambda\alpha}\int_0^\infty\!\int_0^\alpha
 s^{-\lambda}\sin(\lambda\theta)\,\omega(t,s,\theta)\,s\,\dd\theta\,\dd s\\
 &=-\frac1\pi\int_\K h(x)\,\omega(t,x)\dd x .
\end{aligned}
\end{equation}
Since \(h\) is harmonic on \(\K\) and \(\psi_0\) is compactly
supported in its interior, integration by parts gives
\[
 c(0)=-\frac1\pi\int_\K h\Delta\psi_0\dd x=0 .
\]
Since the vorticity stays compactly supported in the interior, we may
differentiate \eqref{eq:moment} using
\(\partial_t\omega=-\diver(\omega\u)\) and integrate by parts against \(h\).
At \(t=0\) this gives
\begin{equation}\label{eq:momentprime}
 c'(0)=-\frac1\pi\int_\K \Delta\psi_0\,
                    \nabla^\perp\psi_0\cdot\nabla h\dd x
       =\frac1\pi\int_\K (D b\,\nabla\psi_0)\cdot\nabla\psi_0\dd x,
 \qquad b=-J\nabla h .
\end{equation}
For the second equality, write \(\nabla^\perp\psi_0\cdot\nabla h
=b\cdot\nabla\psi_0\) and integrate by parts in \(\Delta\psi_0\);
the term \(\tfrac12\int_\K b\cdot\nabla|\nabla\psi_0|^2\dd x\)
vanishes because \(\diver b=0\).

Since \(\Delta h=0\), \(D b\) is symmetric and trace-free.
It is not identically zero, as otherwise \(h\) would be affine.
Fix a unit vector \(e\) and a small interior disk on which
\(e\cdot D b\,e\) is strictly of one sign. For a nonzero real bump
\(\chi\) in that disk, take
\[
 \psi_{0,N}(x)=N^{-1}\chi(x)\cos(N e\cdot x).
\]
Its gradient is
\[
 \nabla\psi_{0,N}(x)=-\chi(x)\sin(N e\cdot x)\,e
 +\frac1N\cos(N e\cdot x)\nabla\chi(x).
\]
Substituting in \eqref{eq:momentprime} gives
\[
\begin{aligned}
 \pi c'(0)
 &=\int_\K \chi^2(e\cdot D b\,e)\sin^2(N e\cdot x)\dd x+O(N^{-1})\\
 &=\frac12\int_\K \chi^2(e\cdot D b\,e)\dd x+O(N^{-1}).
\end{aligned}
\]
The second equality follows by integration by parts in the oscillatory integral.
The leading integral is
nonzero by the choice of the disk. Fix \(N\) large enough that
\(c'(0)\ne0\) and take \(\psi_0=\psi_{0,N}\).
Then \(c(t)=t c'(0)+o(t)\) and is nonzero
for every sufficiently small \(t>0\).

Fix such a time \(t\) and a radius \(r_0>0\) inside the vorticity-free neighborhood.
For \(0<r<r_0\), separation of variables~\cite{kond,grisvard} gives
\[
 \psi(t,r,\theta)=c(t)r^\lambda\sin(\lambda\theta)
 +\sum_{n\ge2}c_n r^{n\lambda}\sin(n\lambda\theta).
\]
Indeed the sine coefficients satisfy \eqref{eq:radialnon} with
\(\lambda\) replaced by \(n\lambda\) and zero right-hand side;
finite energy excludes the negative power. The coefficients
\(c_n r_0^{n\lambda}\) are bounded by the \(L^2\) norm of the trace at \(r=r_0\).
The first velocity mode is homogeneous of degree \(\lambda-1\). To show that the higher modes do not restore \(H^\lambda\) regularity, write \(\lambda=k+\delta\), where \(k=\lfloor\lambda\rfloor\) and
\(0<\delta<1\). For \(r<r_0/2\) we may differentiate the series term by
term: the factor \((r/r_0)^{(n-2)\lambda}\) controls any polynomial in
\(n\) arising from differentiation. Since \(\u=\nabla^\perp\psi\),
\[
 D^k\u(t)=c(t)D^k\nabla^\perp\bigl(r^\lambda\sin(\lambda\theta)\bigr)
             +O(r^{2\lambda-k-1}).
\]
The leading term is homogeneous of degree \(\delta-1\) and is not
identically zero, since \(\lambda\notin\mathbb N\) and \(c(t)\ne0\).
The remainder is \(o(r^{\delta-1})\) uniformly in \(\theta\).
Hence on some angular interval \(|D^k\u(t)|\ge C_t r^{\delta-1}\)
for all sufficiently small \(r\). If \(\u(t)\in H^\lambda(\K_\rho)^2\),
the Sobolev embedding \(H^\delta(\K_\rho)\hookrightarrow L^p(\K_\rho)\),
\(p=2/(1-\delta)\), would give \(D^k\u(t)\in L^p(\K_\rho)\). But for
any sufficiently small \(0<\varepsilon<\rho\),
\begin{equation}\label{eq:endpointloss}
 \int_{\K_\rho}|D^k\u(t)|^p\dd x
 \ge C_t\int_0^\varepsilon r^{p(\delta-1)+1}\dd r
 = C_t\int_0^\varepsilon \frac{\dd r}{r}=\infty .
\end{equation}
Thus the solution is not in
\(H^s(\K_\rho)^2\) for any \(s\ge\lambda\), any \(\rho>0\), and all
sufficiently small \(t>0\). Uniqueness in \(C_tH^\sigma\) rules out
a \(C_tH^s\) solution with the same initial velocity.
\end{proof}

\subsection{Acute wedges with integer corner exponent}
\label{sec:integer}

For \(k=\pi/\alpha\in\mathbb N\), the harmonic term of degree \(k\)
is a polynomial. We first characterize the degree-\((k-2)\) vorticities
that admit a polynomial stream function vanishing on both edges.
We then show that breaking this compatibility produces a logarithmic
term and loss of \(H^k\).

\begin{lemma}[Polynomial resonance]\label{lem:poly}
Let \(k\ge3\) be an integer and \(\alpha=\pi/k\).
For a homogeneous polynomial \(q(x_1,x_2)\) of degree \(k-2\), define
\[
 \mathcal R_k(q)=\frac{2}{\alpha}\int_0^\alpha
              q(\cos\theta,\sin\theta)\sin(k\theta)\dd\theta .
\]
There is a homogeneous polynomial \(Q(x_1,x_2)\) of degree \(k\) with
\(\Delta Q=q\) and \(Q=0\) on both edges if and only if
\(\mathcal R_k(q)=0\).
\end{lemma}

\begin{proof}
Let \(e_r(\theta)=(\cos\theta,\sin\theta)\). For any homogeneous
particular solution \(Q_*\) of degree \(k\), write
\(Q_*(r e_r(\theta))=r^k Q_*(e_r(\theta))\).
Since \(q(r e_r(\theta))=r^{k-2}q(e_r(\theta))\), the equation
\(\Delta Q_*=q\) gives
\((\partial_\theta^2+k^2)Q_*(e_r(\theta))=q(e_r(\theta))\).
Integrating against \(\sin(k\theta)\) by parts gives
\[
 \mathcal R_k(q)=\frac{2k}{\alpha}
           \bigl(Q_*(1,0)+Q_*(\cos\alpha,\sin\alpha)\bigr).
\]
A polynomial particular solution always exists: in complex
coordinates \(z=x_1+i x_2\), a monomial \(z^a\bar z^b\) has a
polynomial antiderivative for \(\Delta=4\partial_z\partial_{\bar z}\)
of degree \(a+b+2\). The real part may be taken for real data.
Adding a multiple of \(r^k\cos(k\theta)\) changes the two boundary
values by opposite amounts. Thus it can remove both precisely when
their sum is zero.
\end{proof}

The resonant power in the radial equation is identified by the identity
\[
 \Delta\bigl(r^k\log r\,\sin(k\theta)\bigr)
       =2k\,r^{k-2}\sin(k\theta).
\]

\begin{lemma}[Detection of the logarithmic mode]\label{lem:resonant}
Let \(k\ge2\) be an integer with \(k\alpha\in\pi\mathbb N\).
Let \(\psi\) be a finite-energy stream function that vanishes on both
edges, and write \(\omega=\Delta\psi\). Suppose the coefficient of
\(\sin(k\theta)\) in the vorticity satisfies
\[
 \frac{2}{\alpha}\int_0^\alpha\omega(r,\theta)\sin(k\theta)\dd\theta
 =a_k\,r^{k-2}+o(r^{k-2})\qquad(r\downarrow0)
\]
with \(a_k\ne0\). Then the corresponding coefficient of the stream
function satisfies
\[
 y(r):=\frac{2}{\alpha}\int_0^\alpha\psi(r,\theta)\sin(k\theta)\dd\theta
 =\frac{a_k}{2k}\,r^k\log r+o(r^k|\log r|)\qquad(r\downarrow0).
\]
In particular, \(\nabla^\perp\psi\) does not belong to \(H^k\) on any
vertex neighborhood.
\end{lemma}

\begin{proof}
In polar coordinates,
\[
 \Delta\bigl(y(r)\sin(k\theta)\bigr)
 =\left(y''(r)+\frac{y'(r)}r-\frac{k^2}{r^2}y(r)\right)\sin(k\theta).
\]
Thus projecting \(\Delta\psi=\omega\) onto \(\sin(k\theta)\) gives
\(y''(r)+y'(r)/r-k^2y(r)/r^2=a_k\,r^{k-2}+o(r^{k-2})\).
Setting \(y=r^k g\), we obtain
\[
 (r^{2k+1}g')'=r^{k+1}(a_k r^{k-2}+o(r^{k-2})),\qquad
 g'(r)=\frac{a_k/(2k)+o(1)}{r}.
\]
In the second formula the integration constant producing \(r^{-k}\)
in \(y\) has been excluded by finite energy. Integrating \(g'\) from a
fixed radius to \(r\) gives the stated logarithmic asymptotic for \(y\).
If \(\nabla^\perp\psi\) belonged to \(H^k\) near the vertex, then
\(y^{(k+1)}\) would belong to \(L^2(r\dd r)\) there:
at fixed \(\theta\), \(\partial_r^{k+1}\) is a linear combination of
Cartesian derivatives of order \(k+1\) with coefficients uniformly bounded in \(\theta\), and the sine
projection is bounded on \(L^2(0,\alpha)\).
Integrating from a fixed interior radius and applying
Cauchy--Schwarz gives
\[
 |y^{(k)}(r)|\le C(1+\sqrt{|\log r|}).
\]
Integrate \(k\) more times down to zero. Since
\(\int_0^r(1+\sqrt{|\log s|})\dd s
\le C r(1+\sqrt{|\log r|})\), the result is a polynomial of degree at
most \(k-1\) plus \(O(r^k(1+\sqrt{|\log r|}))\).
The polynomial must vanish by the displayed asymptotic for \(y\).
This contradicts \(a_k\ne0\).
\end{proof}

\begin{proof}[Proof of Theorem~\ref{th:acute}\textup{(i)} for
\(\lambda\in\mathbb N\)]
Write \(k=\lambda=\pi/\alpha\), so \(k\ge3\). We choose the initial
vorticity so that its terms of degree \(k-2\) cancel in the projection
onto \(\sin(k\theta)\). We choose the linear part
of the initial velocity so that transport breaks this cancellation.

Write \(x=x_0t_0+x_\alpha t_\alpha\), where \(t_0,t_\alpha\) are
the outward-pointing unit tangents along the edges. Reflection across
the angle bisector interchanges \(x_0\) and \(x_\alpha\) and leaves
\(\sin(k\theta)\) unchanged, since \(k\alpha=\pi\). Thus
\begin{equation}\label{eq:q-choice}
 q(x)=x_0^{k-2}-x_\alpha^{k-2},\qquad
 \mathcal R_k(x_0^{k-2})=\mathcal R_k(x_\alpha^{k-2})>0,\qquad
 \mathcal R_k(q)=0 .
\end{equation}
The common projection is positive because both coordinates and
\(\sin(k\theta)\) are positive in the interior. By Lemma~\ref{lem:poly}
there is a homogeneous polynomial \(Q\) of degree \(k\), zero on both
edges, with \(\Delta Q=q\). Set
\[
 Q_2(x)=-(\sin\alpha)x_0x_\alpha,\qquad
 \nabla^\perp Q_2=x_0t_0-x_\alpha t_\alpha .
\]
We take \(\psi_0=\chi(r)(Q_2+Q)\), where \(\chi\) is smooth,
compactly supported and equal to one near the vertex. There
\(\omega_0=\omega_*+q\), with \(\omega_*=\Delta Q_2\) constant.
Since \(k\ge3\), \(Q\) does not affect the linear part of the velocity.

Let \(\Phi_t\) be the \(C^1\) flow of the solution from
Section~\ref{sec:positive} and set \(L(t)=D\Phi_t(\mathbf{0})\).
The flow fixes the vertex and preserves each edge and area. Hence
\(L(t)t_0=\ell(t)t_0\) and \(L(t)t_\alpha=\ell(t)^{-1}t_\alpha\),
where \(\ell(0)=1\) and \(\ell'(0)=1\) by the linear part of the initial
velocity above. For fixed \(t\), substitute
\(\Phi_t^{-1}(x)=L(t)^{-1}x+o(r)\) into \(\omega=\omega_0\circ\Phi_t^{-1}\):
\[
 \omega(t,x)-\omega_*=
 \ell(t)^{-(k-2)}x_0^{k-2}-\ell(t)^{k-2}x_\alpha^{k-2}+o(r^{k-2})
 \qquad(r\downarrow0)
\]
uniformly in angle. By \eqref{eq:q-choice}, the coefficient of
\(r^{k-2}\) in the \(\sin(k\theta)\) projection of \(\omega(t)-\omega_*\) is
\[
 a_k(t)=\bigl(\ell(t)^{-(k-2)}-\ell(t)^{k-2}\bigr)
          \mathcal R_k(x_0^{k-2}).
\]
Since \(\ell(t)>1\) for all sufficiently small \(t>0\), the two terms
no longer cancel. Applying Lemma~\ref{lem:resonant} to
\(\psi(t)-\chi Q_2\), whose Laplacian near the vertex is
\(\omega(t)-\omega_*\), gives \(\u(t)\notin H^k(\K_\rho)^2\)
for every \(\rho>0\), and hence loss of \(H^s\) for all \(s\ge k\).
\end{proof}

\subsection{The quadrant}\label{sec:quadrant-loss}

\begin{proof}[Proof of Theorem~\ref{th:acute}\textup{(ii)} for \(s\ge4\)]
Let
\[
 \psi_0(x,y)=\chi(r)\bigl(-xy+\tfrac12 x^2y^2\bigr),\qquad \u_0=\nabla^\perp\psi_0,
\]
where \(\chi\) is a smooth compactly supported radial cutoff equal to one
near the origin. Near the vertex, \(\u_0=(x-x^2y,-y+xy^2)\) and
\(\omega_0=x^2+y^2\). As in Section~\ref{sec:integer}, the flow of the
lower-order solution satisfies
\[
 D\Phi_t(\mathbf0)=\operatorname{diag}(\ell(t),\ell(t)^{-1}),\qquad
 \ell(0)=1,\quad\ell'(0)=1 .
\]
The transport formula gives
\[
 \omega(t,x,y)=\ell(t)^{-2}x^2+\ell(t)^2y^2+o(r^2).
\]
The coefficient of \(\sin(4\theta)\) in this expansion is \(a_4(t)r^2+o(r^2)\), where
\[
 \begin{aligned}
 a_4(t)
 &=\frac4\pi\int_0^{\pi/2}
 \bigl(\ell(t)^{-2}\cos^2\theta+\ell(t)^2\sin^2\theta\bigr)\sin(4\theta)\dd\theta\\
 &=\frac{4}{3\pi}\bigl(\ell(t)^{-2}-\ell(t)^2\bigr).
 \end{aligned}
\]
Since \(\ell(t)>1\) for all sufficiently small \(t>0\),
Lemma~\ref{lem:resonant} gives \(\u(t)\notin H^4(\K_\rho)^2\) for every
\(\rho>0\). The assertion follows by Sobolev inclusion.
\end{proof}

\subsection{Obtuse wedges}
\label{sec:obtuse}

\begin{proof}[Proof of Theorem~\ref{th:acute}\textup{(iii)}]
Here \(1<\lambda=\pi/\alpha<2\). Choose
\(\psi_0\in C_c^\infty(\K)\) by the construction in Section~\ref{sec:noninteger},
now with this value of \(\lambda\), and set
\(\omega_0=\Delta\psi_0\), \(\u_0=\nabla^\perp\psi_0\).
If a \(C_tH^s\) solution existed for any \(s>2\), its Lipschitz flow
would keep the vorticity in a compact interior set for short times.
The moment calculation \eqref{eq:momentprime} and the divergence in
\eqref{eq:endpointloss} apply unchanged for \(1<\lambda<2\) and exclude
\(H^\lambda\), contradicting \(H^s\subset H^\lambda\).

For these data Agrawal and Nahmod~\cite[Theorem~3.5]{an} construct
a global weak solution in their bounded-vorticity class. We use its
Lagrangian representative
\(\omega(t)=\omega_0\circ X(t)^{-1}\), with the velocity recovered by
the wedge Biot--Savart law.

We check finite energy on the smooth bounded simply connected domains
\(\K_\varepsilon\) in the exhaustion of~\cite[proof of Theorem~3.5]{an}.
For all sufficiently small \(\varepsilon\), they contain
\(\operatorname{supp}\psi_0\) in their interior. Take the initial
vorticity to be exactly \(\Delta\psi_0\) there. This is an admissible
approximating sequence in that proof: its zero extension equals
\(\omega_0\), its \(L^1\) and \(L^\infty\) norms are independent of
\(\varepsilon\), and its Dirichlet stream is \(\psi_0\) by uniqueness.
The smooth solutions therefore have the common initial kinetic energy.
At each fixed \(t\), Step~2 of that proof gives pointwise convergence
of the zero-extended velocities in the interior along the extracted
subsequence. Fatou's lemma gives
\[
 \|\u(t)\|_{L^2(\K)}^2
 \le\liminf_{\varepsilon\downarrow0}\|\u_\varepsilon(t)\|_{L^2(\K_\varepsilon)}^2
 =\|\u_0\|_{L^2(\K)}^2 .
\]

Fix \(T<\infty\). By~\cite[Lemma~3.6]{an}, \(X\) and \(X^{-1}\)
are jointly continuous in the interior, and each \(X(t)\) maps
\(\K\) homeomorphically onto itself. The swept support
\(S_T=X([0,T]\times\operatorname{supp}\omega_0)\) is consequently
a compact subset of \(\K\). Enlarge the initial support slightly
inside \(\K\); its image over \([0,T]\) is still contained in a compact
interior set. On that set the local log-Lipschitz bound
of~\cite[Lemma~3.3]{an} gives a spatial H\"older modulus for the inverse
flow, uniform for \(0\le t\le T\), by the Osgood estimate for particle
separation. Thus the transported scalar is locally \(C^{0,\gamma_T}\)
there for some \(\gamma_T>0\). Interior Schauder estimates on smaller
patches give a local \(C^{1,\gamma_T}\) bound for \(\u\), using its
uniform energy bound for the lower-order term. The differentiated flow
equation then gives \(C^{1,\gamma_T}\) regularity of the forward and
inverse flow near the transported support. Iterating the interior
elliptic estimate and the flow equation on this tube gives
\(\omega(t)\in C_c^\infty(\K)\).

Use the finite-energy velocity representative determined by the transported
vorticity. On each finite time interval the swept support lies in a fixed
ball \(B_R\), and \(\omega(t)\to\omega_0\) in \(L^2(\K)\) as \(t\downarrow0\)
by dominated convergence on \(S_T\). If \(\phi\) denotes the zero-trace stream of
\(\u(t)-\u_0\), then \(\Delta\phi=\omega(t)-\omega_0\).
Testing by \(\phi\) and using \eqref{eq:stream-hardy} gives
\[
 \|\u(t)-\u_0\|_2^2\le R\|\omega(t)-\omega_0\|_2\|\phi/r\|_2
 \le C_\alpha R\|\omega(t)-\omega_0\|_2\|\u(t)-\u_0\|_2.
\]
In particular, \(\u(t)\to\u_0\) strongly in \(L^2\). Testing the vorticity
equation against a compactly supported cutoff of \(h=r^{-\lambda}\sin(\lambda\theta)\),
equal to \(h\) on a neighborhood of the swept support, yields
\[
 c(t)-c(0)=-\frac1\pi\int_0^t\!\int_\K
 \omega(\tau,x)\u(\tau,x)\cdot\nabla h(x)\dd x\dd\tau .
\]
Here \(c(t)\) is given by \eqref{eq:moment}. On \(S_T\) the gradient
of \(h\) is bounded. The two \(L^2\) convergences imply
\(\omega(t)\u(t)\to\omega_0\u_0\) in \(L^1\), so division by \(t\)
and passage to \(t\downarrow0\) give the right derivative in
\eqref{eq:momentprime}. Hence \(c(t)=tc'(0)+o(t)\) with
\(c'(0)\ne0\). By \eqref{eq:endpointloss}, \(\u(t)\notin H^\lambda(\K_\rho)^2\)
for every \(\rho>0\) and all sufficiently small \(t>0\).
\end{proof}

\section{Bounded domains with finitely many corners}\label{sec:bounded}

We extend the Hodge and logarithmic estimates to curvilinear polygons.
The main additional point is the preservation of the vertex compatibility
condition under boundary straightening at right angles.

\subsection{The Hodge estimate on a curvilinear polygon}

\begin{lemma}[Hodge estimate on a curvilinear polygon]\label{lem:bounded-shift}
Let \(s>2\) and \(\Omega\) satisfy the geometric hypotheses of
Theorem~\ref{th:bounded}, including the angle condition \eqref{eq:bounded-angles}.
Fix \(b\in\{1,s\}\) and let \(\omega\in H^{b-1}(\Omega)\).
If \(b=s\), assume that \(\omega\) vanishes at every right-angle
vertex; for \(b=1\) no vertex condition is required.
Let \(\psi\in H^1_0(\Omega)\) solve \(\Delta\psi=\omega\).
Then \(\u=\nabla^\perp\psi\) belongs to \(H^b(\Omega)^2\) and satisfies
\begin{equation}\label{eq:bounded-shift}
 \|\u\|_{H^b(\Omega)}
 \le C_{\Omega,b}\|\omega\|_{H^{b-1}(\Omega)}.
\end{equation}
The vertex condition at \(b=s\) holds whenever
\(\omega=\operatorname{curl}\u_0\) for some \(\u_0\in H^s_\sigma(\Omega)\).
\end{lemma}

\begin{proof}
Testing the Dirichlet equation with \(\psi\) and using Poincar\'e's
inequality gives \(\|\psi\|_{H^1(\Omega)}\le C_\Omega\|\omega\|_2\).
To estimate the higher derivatives near a vertex, translate it to zero.
Let \(\gamma_0,\gamma_1\) be the outgoing
arclength parametrizations of the arcs, \(t_i=\gamma_i'(0)\).
The tangent vectors \(t_0,t_1\) are linearly independent. In the oblique coordinates
\(x=x_0t_0+x_1t_1\), put
\[
 F(x)=\gamma_0(x_0)+\gamma_1(x_1),\qquad F_\rho(y)=\rho^{-1}F(\rho y).
\]
Then \(DF(\mathbf{0})=I\); near zero \(F\) maps the model sector onto the
physical corner and maps each straight edge to the corresponding boundary arc. The inverse function
theorem applies by extending the parametrizations across zero.
Writing \(v(y)=\psi(F(\rho y))\), \(J_\rho=\det DF_\rho\), and
\(A=J_\rho(DF_\rho)^{-1}(DF_\rho)^{-T}\), we have
\[
 \diver(A\nabla v)=\rho^2 J_\rho\,\omega(F(\rho y)),
 \qquad v(rt_i)=0\quad(i=0,1).
\]
On a fixed sector of radius four, \(A(\mathbf{0})=I\) and
\(\|A-I\|_{W^{\lceil s\rceil,\infty}}\le C_\Omega\rho\):
each derivative of positive order of \(DF_\rho\) gains a factor
of \(\rho\); the zeroth order follows from \(DF_\rho(\mathbf{0})=I\).
Extend \(A-I\) by a cutoff, unchanged for \(|y|<2\) and zero for
\(|y|>3\), retaining the same estimate.

Choose a smooth radial \(\chi=1\) on \(|y|<1\), supported in \(|y|<2\).
On the entire model wedge the energy stream \(\chi v\) then satisfies
\[
 \diver(A\nabla(\chi v))=g,\qquad
 g=\chi\rho^2 J_\rho\,\omega(F(\rho y))
      +2A\nabla\chi\cdot\nabla v+v\diver(A\nabla\chi).
\]
For either \(b\) in \eqref{eq:bounded-shift}, \(g\in H^{b-1}\), with
norm bounded by \(C_{\Omega,b,\rho}
(\|\omega\|_{H^{b-1}(\Omega)}+\|\psi\|_{H^1(\Omega)})\).
Indeed, all cutoff derivatives are supported away from the vertex;
there ordinary interior and smooth-wall Dirichlet regularity apply,
including at fractional order. The physical and straight norms on
these patches are equivalent by the chain rule, change of variables
and interpolation. At \(b=s\) and a right angle, \(g(\mathbf{0})=0\) whenever
\(\omega(\mathbf{0})=0\).

For \(f\) supported in the model sector of radius three, let \(Gf\)
solve \(\Delta Gf=f\) with zero boundary trace in the completion of
\(C_c^\infty(\K)\) in gradient norm (here \(\K\) is the model wedge).
Angular Hardy \eqref{eq:stream-hardy} bounds
\(|\int f\varphi|\le C\|f\|_2\|\nabla\varphi\|_2\); energy inversion and
Lemma~\ref{lem:shift} for \(\nabla^\perp Gf\) therefore give
\[
 \|\nabla Gf\|_{H^b}\le C_{\alpha_j,b}\|f\|_{H^{b-1}},
\]
with \(f(\mathbf{0})=0\) only in the right-angle case \(b=s\).
Use the Banach space of these zero-trace energy streams with
\(\|\nabla w\|_{H^b}<\infty\), and solve
\[
 w=G\bigl[g-\diver((A-I)\nabla w)\bigr].
\]
The perturbation has compact support and satisfies
\[
 \|\diver((A-I)\nabla w)\|_{H^{b-1}}
 \le C_b\|A-I\|_{W^{\lceil b\rceil,\infty}}\|\nabla w\|_{H^b}
 \le C_{\Omega,b}\rho\|\nabla w\|_{H^b}.
\]
Here we have used the standard Sobolev multiplier estimate. In the right-angle case with \(b=s>2\), \(w\) is \(C^2\) up to the vertex. Since \(w\) vanishes on both edges, differentiation along each edge gives \(\nabla w(\mathbf{0})\cdot t_i=0\) for \(i=0,1\). The two tangents are linearly independent, so \(\nabla w(\mathbf{0})=0\). Together with \(A(\mathbf{0})=I\), this gives \(\diver((A-I)\nabla w)(\mathbf{0})=0\).

Fix \(\rho>0\) small enough to make this a contraction. By uniform
ellipticity the solution in the energy class is unique, so \(w=\chi v\).
Returning to the physical coordinates and summing the estimates
over a finite cover of \(\Omega\) gives \eqref{eq:bounded-shift}.

Finally, let \(\omega=\operatorname{curl}\u_0\) with
\(\u_0\in H^s_\sigma(\Omega)\). At a corner a continuous tangent velocity is parallel to both tangent
lines at their intersection, hence \(\u_0(\mathbf{0})=0\). At a right angle
choose orthonormal axes along the two outgoing tangents. Differentiating
\(\u_0(\gamma_i(r))\cdot n_i(r)=0\) once at \(r=0\) gives
\[
 (D\u_0(\mathbf{0})t_i)\cdot n_i(0)=-\u_0(\mathbf{0})\cdot n_i'(0)=0,\qquad i=0,1 .
\]
Here \(s>2\) ensures \(C^1\) velocity up to the vertex. Both
off-diagonal entries of \(D\u_0(\mathbf{0})\) vanish in these orthonormal axes,
so \(\omega(\mathbf{0})=0\).
\end{proof}

\subsection{The velocity gradient on a bounded domain}

To bound \(\|\nabla\u\|_\infty\) logarithmically in the \(H^s\)
norm, we first prove the large-\(p\) estimate
\begin{equation}\label{eq:bounded-log}
 \|\nabla\u\|_{L^p(\Omega)}\le C_\Omega p\|\omega\|_\infty,
 \qquad 4\le p<\infty .
\end{equation}
All angles in \eqref{eq:bounded-angles} are at most \(\pi/2\).
Di Plinio and Temam \cite[Theorem 1]{dp} prove the required
Dirichlet \(W^{2,p}\) bound on domains that agree with a straight
sector near each vertex. To apply it on a curved corner patch, we
transfer the stream equation to such a sector by a conformal change
of coordinates.

Put \(M=\|\omega\|_\infty\). Near a corner write
\(\tau=\alpha_j/\pi\) and \(\lambda_j=1/\tau\ge2\). Let \(G\) map a
straight sector conformally onto the curvilinear corner, carrying the vertex
to the vertex. For irrational \(\tau\), Wigley's same-angle expansion
has the form \(zP(z,z^{\lambda_j})+o(|z|^{N-\varepsilon})\).
For \(\tau=a/b\) in lowest terms, the polynomial \(P\) has the
additional argument \(z^b\log z\). In both cases \(P(0)\ne0\), and
the expansion can be differentiated twice
\cite[Theorem~2, pp.~1436--1437]{wigley}. The edge regularity in
Theorem~\ref{th:bounded} allows \(N\ge3\). A term involving
\(z^{\lambda_j}\) has total degree at least \(1+\lambda_j\ge3\).
A logarithmic term has degree at least \(1+b\ge3\), including at a
right angle, where \(a/b=1/2\). Thus \(G'(z)\to A\ne0\)
and \(G''(z)\) stays bounded. On a smaller patch
\((G^{-1})'=1/(G'\circ G^{-1})\) and
\((G^{-1})''=-(G''/(G')^3)\circ G^{-1}\) give the same bounds
for the inverse chart, with both Jacobians bounded away from zero.

Set \(v=\psi\circ G\), so \(\Delta v=|G'|^2\omega\circ G\).
Cut off by a smooth function \(\chi\) which is one near the vertex
and vanishes before the outer boundary of the chart. The localized
stream has zero trace on a bounded model domain that coincides
with the sector around its support and is smoothly closed off
farther out. Its Laplacian is
\[
 f=\chi |G'|^2\,\omega\circ G+2\nabla\chi\cdot\nabla v+v\Delta\chi,
 \qquad \|f\|_\infty\le C_\Omega M.
\]
To see the last bound, the cutoff derivatives are supported on a
fixed annulus away from the vertex. Interior and flat-wall local
\(W^{2,4}\) estimates there bound \(v,\nabla v\) in \(L^\infty\)
by \(C(\|\omega\|_\infty+\|\psi\|_{H^1(\Omega)})\le C_\Omega M\).
On this model domain all angles are at most \(\pi/2\), so the
singular projection in~\cite[Theorem~1]{dp} is zero. Applying its
\(W^{2,p}\) estimate to \(\chi v\) and using
\(\|f\|_{L^p}\le|\Omega_{\rm model}|^{1/p}\|f\|_\infty\), we get
\(\|D^2v\|_{L^p}\le C_\Omega pM\) on the smaller patch; the same
estimate at \(p=4\), Poincar\'e and Sobolev embedding give
\(\|\nabla v\|_\infty\le C_\Omega M\) there. The chain rule for
\(\psi=v\circ G^{-1}\) proves \eqref{eq:bounded-log} on this
patch. At a smooth wall point one uses a conformal half-disk chart
with bounded first and second derivatives (local harmonic coordinates
and the Hopf lemma); in the interior one uses a disk. With a cutoff
these are smooth model patches and the same estimate applies.
The finite cover gives \eqref{eq:bounded-log} with a constant
independent of \(p\).

\subsection{Proof of Theorem~\ref*{th:bounded}}

\begin{proof}
We first establish the transport estimate used in the local construction.
In the corner charts of Lemma~\ref{lem:bounded-shift} we use the
componentwise extension from Section~\ref{sec:wedge-transport}.
Combining it with half-plane extensions along the smooth boundary by a
finite partition of unity gives an operator \(E\) bounded on \(H^b\),
\(0\le b\le s\), and on \(L^\infty\), with
\[
 \|\nabla Ev\|_\infty
 \le C_\Omega(\|v\|_\infty+\|\nabla v\|_\infty).
\]
For a Lipschitz velocity \(v\) tangent to the boundary, let \(W\) be
transported on the plane by \(Ev\) from \(E\omega_0\). The flow
preserves \(\Omega\) and fixes its vertices. Hence \(W|_\Omega\) is
the vorticity transported by \(v\), and
\(\|W(t)\|_\infty=\|E\omega_0\|_\infty\le C_\Omega\|\omega_0\|_\infty\).

We now use the iteration \eqref{eq:picard-w}--\eqref{eq:picard-u}
with the orthogonal projection onto \(L^2_\sigma(\Omega)\). At a
right-angle vertex the initial vorticity vanishes by
Lemma~\ref{lem:bounded-shift}, so each transported iterate vanishes
there as well. Estimate~\eqref{eq:bounded-shift} at \(b=s\) gives
the uniform local bound and at \(b=1\) controls the velocity differences
in \(H^1\). The contraction, strong time continuity and continuous
dependence now follow as in Proposition~\ref{prop:wedge-local}.

For the resulting solution, take \(v=\u\) and set
\(Y=e+\|\u_0\|_2+\|W\|_{H^{s-1}(\R^2)}\).
For \(0<\delta<\min(1,s-2)\), the Hodge estimate and Sobolev embedding give
\[
 \|\u\|_{H^s}+[\nabla\u]_{C^{0,\delta}(\overline\Omega)}
 \le C_{\Omega,s,\delta}Y .
\]
On a bounded Lipschitz domain there exist \(c,\rho_0>0\) such that
\(|\Omega\cap B_\rho(x)|\ge c\rho^2\) for \(x\in\overline\Omega\),
\(0<\rho\le\rho_0\). Average \(\nabla\u\) over this set and use
\eqref{eq:bounded-log} with \(M=\|\omega_0\|_\infty\):
\[
 |\nabla\u(x)|\le C_\Omega \rho^{-2/p}pM+C_\Omega\rho^\delta Y.
\]
With \(\rho=\min(1,\rho_0)Y^{-1/\delta}\) and \(p=\max(4,\log Y)\)
this gives \(\|\nabla\u\|_\infty\le C_{\Omega,s,\delta}(1+M)(1+\log Y)\).
Also \(\|\u\|_\infty\le C_\Omega(\|\u\|_2+\|\nabla\u\|_\infty)\):
use local averaging and a finite cover by bi-Lipschitz patches.
Kinetic energy is conserved in \(\Omega\). Thus the plane transport
estimate \eqref{eq:tame} yields
\[
 Y'(t)\le C\,Y(t)(1+\log Y(t)),
 \qquad C=C(\Omega,s,\|\u_0\|_{H^s}).
\]
Integration bounds \(Y\) on each finite interval, uniformly on
bounded sets of initial data. This proves global existence and
continuous dependence; uniqueness follows from the local theory.
\end{proof}

\medskip
\noindent\textbf{Acknowledgements.} This research was supported by the National Natural Science Foundation of China under grant 12331008.

{\linespread{1}\selectfont
\let\originalthebibliography\thebibliography
\renewcommand{\thebibliography}[1]{\originalthebibliography{#1}\setlength{\itemsep}{0pt}}
\bibliographystyle{IEEEtran}
\bibliography{Wedge_Euler_References}}
\end{document}